\documentclass[12pt,a4paper]{article}
\usepackage[T1]{fontenc}
\usepackage[british]{babel}
\usepackage{mathptmx}
\usepackage{amsthm,amsmath,amssymb}
\usepackage{pstricks}
\psset{xunit=1mm,yunit=1mm,runit=1mm,linewidth=0.5pt}
\newrgbcolor{dblue}{0 0 .5}
\usepackage[colorlinks,citecolor=blue]{hyperref}

\newtheorem{theorem}{Theorem}
\newtheorem{lemma}[theorem]{Lemma}

\theoremstyle{definition}

\newtheorem{assumption}[theorem]{Assumption}

\newcommand{\mb}{\mbox{}}

\newcommand{\ms}{\mathsf}
\newcommand{\vari}{gray}
\newcommand{\qa}{\textnormal{\char`'}}
\newcommand{\qb}{\textnormal{!}}
\newcommand{\quu}[2][]{{#1\qb}#2{#1\qb}}
\newcommand{\quo}[2][]{{\color{\vari} #1\qb}#2{\color{\vari} #1\qb}}
\newcommand{\tyhja}{\textnormal{\textvisiblespace}}
\newcommand{\const}[1]{\underline{#1}}

\newcommand{\fal}[1]{\forall #1:}
\newcommand{\exi}[1]{\exists #1:}

\newcommand{\Vali}{\par\bigskip\noindent}

\title{\emph{Strings First, then Arithmetic Can Make Incompleteness Much Easier}}

\author{Antti Valmari\\
\small{Faculty of Information Technology, University of Jyväskylä, FINLAND}%
}

\begin{document}
\maketitle

\begin{abstract}
\noindent
We prove three versions of Gödel's first incompleteness theorem, including
Rosser's variant, in a technically much simpler way than in standard proofs.
We establish them first for character strings and then as corollaries for
natural numbers.
The diagonal lemma becomes almost trivial.
The most complicated result needed from number theory is that every divisor of
a prime power is a prime power.
The only major ingredient left to be proved elsewhere is that Turing machines
can compute any partial function whose computation can be described precisely
in words.
Along the way, we present a remarkably simple proof of a version of Tarski's
undefinability theorem for character strings.
\end{abstract}

\section{Introduction}\label{S:intro}

The theory of character strings is known as \emph{concatenation theory}.
The name \emph{string theory} is also used~\cite{CFM74}.
It was already studied by Tarski~\cite{Tar35}.
It has been known from early on that Gödel's first incompleteness theorem also
applies to it~\cite{Qui46}.
In~\cite{CFM74,Qui46}, the result was transferred from natural numbers.
An easy-to-read introduction comparing concatenation theory to the theory
of natural numbers can be found in~\cite{KrM21}, whose new results focus on
subsystems using bounded quantifiers.

In this article, we proceed in the same direction as one proof
in~\cite{Smu61}: from concatenation theory to natural numbers.
While~\cite{Smu61} used rather abstract machinery, we avoid concepts that are
not widely known in mainstream mathematics.
Our aim is to replace the technically complicated constructions found in
established proofs with significantly simpler ones.
We use the following idea~\cite[p.~96]{Qui62}.
\begin{center}
``yields a nontheorem when appended to its own quotation''\\
yields a nontheorem when appended to its own quotation
\end{center}
However, we employ a trick to properly deal with the quotation marks.

We first prove a concatenation theory version of Tarski's undefinability
theorem.
Then we prove the ``true but unprovable'' version (that is, the semantic
version) of Gödel's first incompleteness theorem in concatenation theory.
We transfer the result in a simple way to arithmetic, that is, the theory of
natural numbers with zero, one, addition, and multiplication.
Then we do the same to Gödel's and Rosser's versions.

Because the results require the proof system to be computable or computably
enumerable (that is, recursive or recursively enumerable), the proofs must
rely on some formal definition of these notions.
We use definitions based on Turing machines.
We take it as known that Turing machines can implement any algorithm that can
be described precisely in words.
This is the only part of the proofs that we did not make fairly simple
technically.
On the one hand, after Gödel's time it has become self-evident that computers
can process character strings and natural numbers in the ways required by the
proofs.
On the other hand, proving these rigorously would require replicating much of
everyday programming knowledge in the proofs, which would clearly be
unreasonable.

For the same reason, while we do mention Robinson's arithmetic~\cite{Rob50} as
a way of expressing the knowledge on natural numbers that the proof system is
assumed to have, we do that only as a side issue.
In the mainline, we describe the same as a set of computational skills on
natural numbers.
A small and very natural set suffices.

Our background information on Gödel's theorems is taken
from~\cite{Raa22,Ken22}.
Like many others who try to explain what incompleteness is about, we were
greatly inspired by Hofstadter's book~\cite{Hof79}.

In~\cite{Grz05,GrZd08}, the notions of a computable function and a computable
set were redeveloped using the primitive notion of ``discernibility'', which
means that two objects can be algorithmically recognised as distinct.
It is then shown that the set of true formulas about character strings is not
``discernible''.
This result is essentially the same as Theorem~\ref{T:kevyt_merkkijono}, but
the technical details of the proof are substantially different.
Whereas we aim for technical simplicity of the proof,~\cite{Grz05,GrZd08} aim
for the smallest possible set of primitive notions that leads to
undecidability.

The ``true but unprovable'' version of our results was originally presented
in~\cite{Val14}, although the self-reference construction has since been
simplified.
The simple proofs of Tarski's undefinability theorem, Gödel's version, and
Rosser's version are new.

\section{Character strings and formulas about them}\label{S:merkkijonot}

An \emph{alphabet} is any non-empty finite set $\Sigma$.
A \emph{character string} (or simply a \emph{string}) is a finite sequence of
symbols from the alphabet, that is, a function $\{1, \ldots, n\} \to \Sigma$,
where $n \in \mathbb{N}$ is the \emph{length} of the string.
The length of the string $\alpha$ is denoted by $|\alpha|$.
The \emph{empty string} is the unique string of length $0$.
The set of all strings over $\Sigma$ is denoted by $\Sigma^*$.

If $\alpha$ and $\beta$ are strings, then $\alpha \beta$ denotes the string
obtained by appending $\beta$ to $\alpha$ (the \emph{concatenation} of
$\alpha$ and $\beta$).
In other words, if $\alpha: \{1, \ldots, n\} \to \Sigma$ and $\beta: \{1,
\ldots, m\} \to \Sigma$, then $\alpha \beta: \{1, \ldots, n+m\} \to \Sigma$,
where $(\alpha \beta)(i) = \alpha(i)$ when $1 \leq i \leq n$ and $(\alpha
\beta)(i) = \beta(i-n)$ when $n+1 \leq i \leq n+m$.
Concatenation of strings is associative, that is, $(\alpha \beta) \gamma =
\alpha (\beta \gamma)$ for all strings $\alpha$, $\beta$, and $\gamma$.

\Vali
Our goal is a first-order language in which one can express statements
concerning character strings belonging to the language itself.
Therefore, we must specify not only what constant, variable, function, and
relation symbols our language has, but also how they are represented as
character strings.

In order for our language to express formulas that may contain string
constants and variables, we assume that the alphabet contains at least the
following symbols: $\qa$ $\qb$ $v$ $0$ $1$ $($ $)$ $=$ $\neg$ $\wedge$ $\vee$
$\rightarrow$ $\leftrightarrow$ $:$ $\forall$ $\exists$\:.
For technical reasons, we assume that it also contains the symbol \tyhja.
In addition, the alphabet may contain other symbols as needed in each context.

When applying the results to natural numbers in Section~\ref{S:lukuihin}, we
add the symbols $+$ and $\cdot$ to the alphabet for addition and
multiplication.
Thus, there is no single language of character strings, but rather one
language for each alphabet.
From now on, we assume that some alphabet has been chosen, and we speak of the
(single) language of character strings determined by it.

Our language has countably infinitely many constant symbols for each character
string.
Their representation is somewhat unusual, and we will return to it shortly.
There are no other constant symbols.

A first-order language must have infinitely many variable symbols, and the
beginning and end of a variable symbol must be recognisable.
There are many ways to satisfy these requirements, but unfortunately each of
them either makes formulas hard for humans to read or complicates details
later on.
Therefore, we use a compromise.

A variable symbol of our formal language is any string of the form $v1 \cdots
v$, where $\cdots$ is any finite sequence of the symbols $0$ and $1$.
Thus, it consists of two letters $v$ with a positive integer between them,
expressed as a bit string without leading zeros.
However, for ease of reading, we do not write them in formulas; instead, we
use lowercase Greek letters other than $\varphi$ and $\chi$ in their place,
possibly decorated with $'$ or a subscript.
As usual, the \emph{metalanguage} refers to the language in which we present
the formulas, and which is therefore not entirely the same as our formal
language.

Our language has one function symbol: concatenation of character strings.
It has no explicit symbol of its own; instead, the next term is placed
immediately after the previous one.
Parentheses may be used around terms in our language in the usual way.
Accordingly, terms are non-empty strings of the form $t_1 t_2 \cdots t_n$,
where each $t_i$ is either a constant symbol, a variable symbol, or of the
form $(t'_i)$, where $t'_i$ is a term.
The continuation of such a sequence is recognised by the fact that the next
symbol is $\qa$, $\qb$, $v$, or $($.
This method of recognition is reliable because the syntax as a whole is such
that a term can be immediately followed only by $)$, $=$, $\wedge$, $\vee$,
$\rightarrow$, $\leftrightarrow$, another term, or the end of the formula.

The language has no relation symbols other than $=$.

From this point onwards, formulas are defined in the usual way, with a slight
modification.
The quantifiers have the lowest precedence, that is, they are evaluated last.
To emphasise this and to make it easier for humans to parse quantifier
expressions, there is a colon $:$ after the introduction of the quantified
variable.
This convention was chosen to make our result a bit more Quine-like, and to
reduce the need for parentheses in long formulas.
It resembles conventions in many formal methods.
So the evaluation order from first to last is $\neg$ $\wedge$ $\vee$
$\rightarrow$ $\leftrightarrow$ quantifiers.

Formulas of our formal language are unbroken strings, but for readability and
because of the limited page width, whitespace may be used in the metalanguage
and a formula may be split across multiple lines.

\Vali
\newcommand{\esimJono}{\fal{\sigma} {\sigma = \sigma}}%
Any character string can be represented as a constant symbol as follows.
Let $n$ be the smallest natural number such that the string to be represented
does not contain a substring consisting of $n$ occurrences of the symbol $\qa$
followed by $\qb$.
Such an $n$ certainly exists, because at least the length of the string to be
represented suffices.
A constant symbol is represented as a string consisting first of at least $n$
occurrences of the symbol $\qa$, then $\qb$, then the content of the string to
be represented as such, then the same number of occurrences of the symbol
$\qa$ as at the beginning, and finally $\qb$.

For example, $\esimJono$ can be represented in the following ways:
$\quu{\esimJono}$, $\quu[\qa]{\esimJono}$, $\quu[\qa\qa]{\esimJono}$, \ldots.
The empty string can be represented in the following ways: $\quu{}$,
$\quu[\qa]{}$, $\quu[\qa\qa]{}$, \ldots.
The string $\qb$ cannot be represented without any occurrences of the symbol
$\qa$, but it can be represented in the following ways: $\quu[\qa]{\qb}$,
$\quu[\qa\qa]{\qb}$, $\quu[\qa\qa\qa]{\qb}$, \ldots.

To make formulas easier to read, we will henceforth display the $\qa$ and
$\qb$ symbols used to delimit strings in \textcolor{\vari}{grey}.
The grey colour belongs solely to the metalanguage; as far as the formal
language is concerned, a grey symbol and a black symbol are completely the
same.
If you are reading this on a screen and the grey is not visible clearly
enough, highlighting the passage with your computer's text selection tool may
help.
Using grey, the representations of the string $\qb$ are $\quo[\qa]{\qb}$,
$\quo[\qa\qa]{\qb}$, $\quo[\qa\qa\qa]{\qb}$, \ldots.
The string $\qa\qb$ can be represented in the following ways:
$\quo[\qa\qa]{\qa\qb}$, $\quo[\qa\qa\qa]{\qa\qb}$,
$\quo[\qa\qa\qa\qa]{\qa\qb}$, \ldots.

We use the metalanguage notation $\qa \cdots \qa$ to denote a string
consisting of a chosen number of occurrences of the symbol $\qa$.
When reading from left to right, the end of a constant symbol can be
recognised uniquely, because the initial sequence of the form $\qa \cdots \qa
\qb$ does not occur in the content of the string and cannot partially overlap
with the sequence $\qa \cdots \qa \qb$ that marks the intended end.

This peculiar representation was chosen because it makes it easy to write
formulas that talk about themselves.
Let $\varphi(\sigma)$ be a formula in which no variable other than $\sigma$
occurs free.
Let $n$ be the larger of $2$ and the length of the longest substring of
$\varphi(\sigma)$ consisting solely of occurrences of the symbol $\qa$.
Now let the metalanguage expression $\qa \cdots \qa$ denote the string
consisting of $n$ occurrences of the symbol $\qa$ and nothing else.
The term $\quo{\qa \cdots \qa} \quo[\qa\qa]{\qa\qb}$ represents the string
consisting of $n+1$ occurrences of the symbol $\qa$ followed by $\qb$, yet
the term itself contains no more than $n$ consecutive occurrences of $\qa$.

The above-mentioned term $\quo{\qa \cdots \qa} \quo[\qa\qa]{\qa\qb}$ neither
starts nor ends with the symbol $\qa$.
As a consequence, the string below (shown as such, without the surrounding
delimiters) does not contain more than $n$ consecutive occurrences of $\qa$.
\begin{center}
$\exi{\sigma} %
\varphi(
  \sigma \quu{\qa \cdots \qa} \quu[\qa\qa]{\qa\qb}
  \sigma \quu{\qa \cdots \qa} \quu[\qa\qa]{\qa\qb} ) %
\wedge \sigma {~=}$
\end{center}

Thus, the beginning of the top line, the end of the top line, and the bottom
line of the following formula $\chi_\varphi$ give the name $\sigma$ to the
string that is identical to the top line.
The bottom line represents the string mentioned above (the black part), this
time with the delimiters (the grey parts).
The top line shows the beginning of a formula.
Its grey parts delimit string constants.
The middle part of the top line asserts that $\varphi$ holds for the string
consisting first of the content of $\sigma$, then $\qa \cdots \qa \qa \qb$,
then again the content of $\sigma$, and finally $\qa \cdots \qa \qa \qb$ once
more.
This string is identical to $\chi_\varphi$.
Hence, $\chi_\varphi$ is true if and only if $\varphi(\quo[\qa \cdots
\qa]{\chi_\varphi})$ is true, where $\quo[\qa \cdots \qa]{\chi_\varphi}$
denotes the formula $\chi_\varphi$ represented as a string constant.
\begin{equation}\label{E:self-ref}
\begin{array}{c}
\exi{\sigma} \varphi(
  \sigma \quo{\qa \cdots \qa} \quo[\qa\qa]{\qa\qb}
  \sigma \quo{\qa \cdots \qa} \quo[\qa\qa]{\qa\qb} ) %
\wedge \sigma {~=}\\\quo[\qa \cdots \qa\qa]{\exi{\sigma} \varphi(
  \sigma \quu{\qa \cdots \qa} \quu[\qa\qa]{\qa\qb}
  \sigma \quu{\qa \cdots \qa} \quu[\qa\qa]{\qa\qb} ) %
\wedge \sigma {~=}}
\end{array}
\end{equation}
For example, if $\varphi(\sigma)$ is $\neg (\quo{} = \sigma)$, then
$\chi_\varphi$ is the following.
\begin{center}
$\exi{\sigma} \neg (\quo{} =
  \sigma \quo{\qa \cdots \qa} \quo[\qa\qa]{\qa\qb}
  \sigma \quo{\qa \cdots \qa} \quo[\qa\qa]{\qa\qb} ) %
\wedge \sigma {~=}$\\$\quo[\qa \cdots \qa\qa]{\exi{\sigma} \neg (\quo{} =
  \sigma \quu{\qa \cdots \qa} \quu[\qa\qa]{\qa\qb}
  \sigma \quu{\qa \cdots \qa} \quu[\qa\qa]{\qa\qb} ) %
\wedge \sigma {~=}}$
\end{center}

From this, it is only a short step to a counterpart of Tarski's undefinability
theorem for character strings.
\newcommand{\ftrue}{\ms{true}}
\begin{theorem}\label{T:Tarski}
There is no formula $\ftrue(\sigma)$ of character strings whose only free
variable is $\sigma$ such that $\ftrue(\sigma)$ is true if and only if the
content of $\sigma$ is a true closed formula of character strings.
\end{theorem}
\begin{proof}
If $\ftrue(\sigma)$ existed, then by choosing $\neg \ftrue(\sigma)$ for
$\varphi(\sigma)$ above, we would obtain a closed formula $\chi_{\neg \ftrue}$
that says it is false.
More precisely, $\chi_{\neg \ftrue}$ is true if and only if $\neg
\ftrue(\quo[\qa \cdots \qa]{\chi_{\neg \ftrue}})$ is true.
However, the latter means that $\chi_{\neg \ftrue}$ is not true.
Thus, $\chi_{\neg \ftrue}$ is true if and only if $\chi_{\neg \ftrue}$ is not
true.
This is a contradiction.
\end{proof}

\section{Computably enumerable sets of character strings}\label{S:kevyt}

The result we just obtained is not due to our language having weak expressive
power.
We will next argue that its expressive power is, in fact, quite strong.
Indeed, it can mimic computations of Turing machines.
To begin with, we show a few claims about character strings expressed as
formulas.

\newcommand{\eiSisalla}[2]{\neg \exi{\zeta} \exi{\xi} #1 = \zeta #2 \xi}%
\newcommand{\eiSisallaPi}[2]{\neg \exi{\zeta} \exi{\xi} #1 = \zeta \pi \xi
  \vee #2 = \zeta \pi \xi}%
\newcommand{\EIsisallaPi}[4]{\neg \exi{\zeta} \exi{\xi} #1 = \zeta \pi \xi
  \vee #2 = \zeta \pi \xi \vee #3 = \zeta \pi \xi \vee #4 = \zeta \pi \xi}%
Below is how we can state that $\pi$ does not occur as a substring of $\sigma$
or $\rho$.
\begin{equation}\label{E:substring}
\eiSisallaPi{\sigma}{\rho}
\end{equation}
\newcommand{\vainHipsu}[1][\delta]
  {\fal{\alpha} \fal{\beta} #1 = \alpha \beta \rightarrow
  \beta = \quo{} \vee \exi{\gamma} \beta = \quo{\qa} \gamma}%

That $\delta$ consists solely of occurrences of the symbol $\qa$ can be
expressed by stating that no matter how $\delta$ is split in two, the latter
part is either the empty string or begins with the symbol $\qa$.
\begin{equation}\label{E:only'}
\vainHipsu
\end{equation}

The following formula states that $\mu$ is not the empty string, but no matter
how it is split in two, at least one of the parts is the empty string.
In other words, $\mu$ consists of a single symbol.
\newcommand{\yksiMerkki}[1]{\neg(#1 = \quo{}) \ \wedge\ \fal{\alpha}
  \fal{\beta} #1 = \alpha \beta \rightarrow \alpha = \quo{} \vee \beta =
  \quo{}}
\begin{equation}\label{E:single_char}
\yksiMerkki{\mu}
\end{equation}

It is also possible to state that $\sigma$ conforms to the constant symbol
syntax described earlier.
Line 1 of the following formula makes $\sigma$ begin and end with the same
string of the form $\delta \qb$.
Line 3 ensures that the middle part of $\sigma$ does not contain it, using the
same approach as (\ref{E:substring}).
Line 2 is mostly a copy of (\ref{E:only'}).
It makes $\delta$ consist solely of occurrences of the symbol $\qa$.
\begin{center}
\begin{tabular}{rr@{~~}l}
1 & $\exi{\delta} \exi{\gamma}$ &
  $\sigma = \delta \quo[\qa]{\qb} \gamma \delta \quo[\qa]{\qb}$\\
2 & $\wedge$ & $(\vainHipsu)$\\
3 & $\wedge$ & $\eiSisalla{\gamma}{\delta \quo[\qa]{\qb}}$
\end{tabular}
\end{center}

The following rather complicated formula claims that $|\sigma| = |\rho|$.
It does so by stating that $\sigma$ can be transformed into $\rho$ one symbol
at a time.
The transformation is represented by the string $\lambda$.
It is of the form $\pi \sigma_0 \pi \sigma_1 \pi \cdots \pi \sigma_n \pi$,
where $n \in \mathbb{N}$ and, as line 3 states, $\sigma_0 = \sigma$ and
$\sigma_n = \rho$.

Line 1 says that $\pi$ is of the form $\qa \cdots \qa \qb$, again exploiting
(\ref{E:only'}).
Line 2 replicates (\ref{E:substring}) to claim that $\pi$ does not occur as a
substring of $\sigma$ or $\rho$.
Lines 4 and 5 pick out any two consecutive steps $\beta$ and $\gamma$ for
examination.
Lines 7 and 8 use (\ref{E:single_char}), with $\nu$ in the place of $\mu$ in
the latter.
Together with line 6, they ensure that $\beta$ and $\gamma$ are obtained from
each other by changing a single symbol.
\begin{center}%
\begin{tabular}{@{}rr@{~~}l@{~~}l@{~~}l@{~~}l@{}}
1 & $\exi{\lambda} \exi{\pi}$ & \multicolumn{4}{@{}l@{}}{%
  $(\exi{\delta} \pi = \delta \quo[\qa]{\qb} \wedge \vainHipsu)$}\\
2 & $\wedge$ & \multicolumn{4}{@{}l@{}}{$(\eiSisallaPi{\sigma}{\rho})$}\\
3 & $\wedge$ & \multicolumn{4}{@{}l@{}}{%
  $(\exi{\beta} \lambda = \pi \sigma \pi \beta) \wedge
  (\exi{\alpha} \lambda = \alpha \pi \rho \pi)$}\\
4 & $\wedge$ & \multicolumn{4}{@{}l@{}}{%
  $\fal{\alpha} \fal{\beta} \fal{\gamma} \fal{\delta} \lambda = \alpha \pi
  \beta \pi \gamma \pi \delta$}\\
5 && $\wedge$ & \multicolumn{3}{@{}l@{}}{$(\eiSisallaPi{\beta}{\gamma})$}\\
6 && $\rightarrow$ & $\exi{\zeta}$ & \multicolumn{2}{@{}l@{}}{%
  $\exi{\xi} \exi{\mu} \exi{\nu} \beta = \zeta \mu \xi
  \wedge \gamma = \zeta \nu \xi \wedge \neg (\mu = \nu)$}\\
7 &&&& $\wedge$ & $(\yksiMerkki{\mu})$\\
8 &&&& $\wedge$ & $(\yksiMerkki{\nu})$
\end{tabular}%
\end{center}%

The transformation would still work even if the condition $\neg (\mu = \nu)$
were omitted, but the verbal description above would no longer be accurate.

Formulas expressing that two strings have equal length have also been
constructed elsewhere, for instance, by Quine~\cite{Qui46}.
However, our formula is substantially shorter and simpler.

\Vali
Using the same idea, it is possible to prove that computations of Turing
machines can be simulated by formulas on strings.
We use deterministic single-tape Turing machines whose tapes are infinite in
one direction.

It is often assumed that the input and output of a Turing machine cannot
contain the symbol that represents a blank cell.
This causes a problem for the construction presented below.
To avoid it, we add the symbol \tyhja\ to the alphabet of our machine.
Our machine always interprets \tyhja\ in exactly the same way as a blank cell,
and never clears a cell or leaves it blank, but instead writes \tyhja\ into
it.
When the machine halts in the accepting state, the output it produces is taken
to be the contents of the tape from the beginning up to the cell preceding the
read/write head.
This makes it possible to simulate our machine without needing a symbol for
the contents of a blank cell, as \tyhja\ can always be used instead.

A Turing machine has a finite set of \emph{internal states}, which contains at
least the \emph{initial state} $\hat q$ and the \emph{accepting state} $\breve
q$ such that $\breve q \neq \hat q$.
A \emph{configuration} is any triple $(\iota, q, \kappa)$, where $\iota$ is a
string, $q$ is an internal state, and $\kappa$ is a non-empty string.
One can think of $\iota$ as holding the contents of the tape from the
beginning up to the cell preceding the one under the read/write head, and
$\kappa$ as holding the contents from that cell onwards at least far enough to
include every non-blank symbol other than \tyhja\ on the tape.
We allow trailing occurrences of \tyhja\ at the end of $\kappa$ and require
$\kappa$ to be non-empty, because this changes nothing essential while making
things easier later on.
Each configuration has zero or one successor configuration in the manner
described shortly.

Let the alphabet $\Sigma$ include \tyhja\ but exclude the symbol for a
genuinely blank cell, and let $\sigma$ be any string over it.
A \emph{computation on input $\sigma$} is a finite or infinite sequence of
configurations whose first element is $(\quo{}, \hat q, \sigma \tyhja)$, each
subsequent element is the successor of the previous one, and the sequence
terminates if and only if the last configuration has no successor.
Here \tyhja\ ensures that $\kappa$ is not empty even if $\sigma$ is.

An \emph{accepting computation} is a finite computation whose last
configuration has internal state $\breve q$.
The \emph{output} $\rho$ of an accepting computation is the $\iota$ of its
last configuration.
The Turing machine computes the partial function $f: \Sigma^* \to \Sigma^*$
such that $f(\sigma) = \rho$ when the computation is accepting, and otherwise
$f(\sigma)$ has no value.
A \emph{computable function} is a partial function for which there exists a
Turing machine that computes it.
The set accepted by a Turing machine is the set of those inputs for which the
computation is accepting.
A set $A \subseteq \Sigma^*$ is \emph{computably enumerable} if and only if
there exists a Turing machine that accepts it.
(Also relations are sets.)
A set $A \subseteq \Sigma^*$ is \emph{computable} if and only if both it and
its complement are computably enumerable.

A Turing machine has a finite set of \emph{transitions}.
A transition is a quintuple $(q, a, q', a', d)$, where $q$ and $q'$ are
internal states, $q \neq \breve q$, $a$ and $a'$ are symbols, and $d$ is one
of the three values ``left'', ``stay'', and ``right''.
It models the fact that if the internal state is $q$ and the cell under the
read/write head contains $a$, then the Turing machine writes $a'$ into that
cell, moves the read/write head one cell to the left or to the right or leaves
it unmoved, and changes the internal state to $q'$.
For each $q$ and $a$, there is at most one transition.

\newcommand{\acccomp}{\ms{acc\_comp}_T}
\begin{lemma}\label{L:Tk-kaava}
Let $T$ be a Turing machine.
There is a formula $\acccomp(\sigma, \lambda, \rho)$ whose only free variables
are $\sigma$, $\lambda$, and $\rho$, and which is true if and only if
$\lambda$ represents an accepting computation of $T$ on input $\sigma$ with
output $\rho$.
\end{lemma}
\begin{proof}
The transition $(q, a, q', a', d)$ takes the configuration $(\iota, q,
\kappa)$ to the configuration $(\iota', q', \kappa')$ if and only if the
formula $\Delta_{(q, a, q', a', d)}(\iota, \kappa, \iota', \kappa')$ described
next holds.
The formula has no free variables other than $\iota$, $\kappa$, $\iota'$, and
$\kappa'$.
We underline $a$ and $a'$ to remind the reader that they are not variables,
but symbols of the metalanguage representing alphabet symbols that appear as
constant symbols in the formal formula.

If $d$ $=$ ``stay'', then the formula is the following.
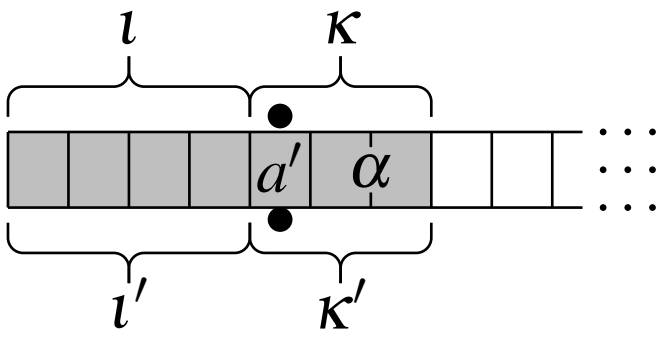
\newcommand{\nauhaYhteinen}{%
\psline(0,8)(38,8)\rput(41,8){$\ldots$}
\psline(0,13)(38,13)\rput(41,13){$\ldots$}
\multiput(0,8)(4,0){10}{\psline(0,0)(0,5)}\rput(41,10.5){$\ldots$}
\rput[b](18,9){$a'$}
\psline[linearc=1](8,18)(8,16)(0,16)(0,14)
\psline[linearc=1](8,18)(8,16)(16,16)(16,14)
\rput[t](8,21){$\iota$}
\rput[b](18,13){$\bullet$}
}
\newcommand{\nauhaUseimmat}{%
\psframe*[linecolor=lightgray](0,8)(28,13)
\nauhaYhteinen
\psline[linearc=1](22,18)(22,16)(16,16)(16,14)
\psline[linearc=1](22,18)(22,16)(28,16)(28,14)
\rput[t](22,21){$\kappa$}
\psframe*[linecolor=lightgray](22,9)(26,12)\rput[b](24,9.3){$\alpha$}
}
\begin{center}\mb\hfill
\raisebox{5ex}{$\iota = \iota' \wedge \exi{\alpha} \kappa = \const{a} \alpha
\wedge \kappa' = \const{a'} \alpha$}\hfill
\begin{pspicture}(44,21)
\nauhaUseimmat
\rput[t](18,8){$\bullet$}
\psline[linearc=1](8,3)(8,5)(0,5)(0,7)
\psline[linearc=1](8,3)(8,5)(16,5)(16,7)
\rput[b](8,0){$\iota'$}
\psline[linearc=1](22,3)(22,5)(16,5)(16,7)
\psline[linearc=1](22,3)(22,5)(28,5)(28,7)
\rput[b](22,0){$\kappa'$}
\end{pspicture}\hfill\mb
\end{center}

If $d$ $=$ ``left'', then we need to refer to the last symbol of $\iota$
without knowing which symbol it is.
Since our language has no symbol variables, we use a string variable $\mu$ and
state using (\ref{E:single_char}) that its value consists of a single symbol.
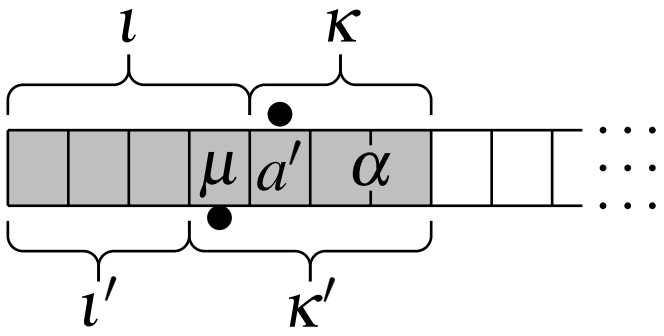
\begin{center}
\raisebox{5ex}{\begin{tabular}{@{}l@{~~}l@{}}
& $\exi{\mu} \iota = \iota' \mu \wedge \exi{\alpha} \kappa = \const{a} \alpha
  \wedge \kappa' = \mu \const{a'} \alpha$\\
$\wedge$ & $\yksiMerkki{\mu}$
\end{tabular}}\hfill
\begin{pspicture}(44,21)
\nauhaUseimmat
\rput[b](14,8.5){$\mu$}
\rput[t](14,8){$\bullet$}
\psline[linearc=1](6,3)(6,5)(0,5)(0,7)
\psline[linearc=1](6,3)(6,5)(12,5)(12,7)
\rput[b](6,0){$\iota'$}
\psline[linearc=1](20,3)(20,5)(12,5)(12,7)
\psline[linearc=1](20,3)(20,5)(28,5)(28,7)
\rput[b](20,0){$\kappa'$}
\end{pspicture}
\end{center}

If $d$ $=$ ``right'', then instead of an empty $\kappa'$, we must arrange for
$\kappa' = \quo{\tyhja}$.
The main case and this case are illustrated in separate pictures.
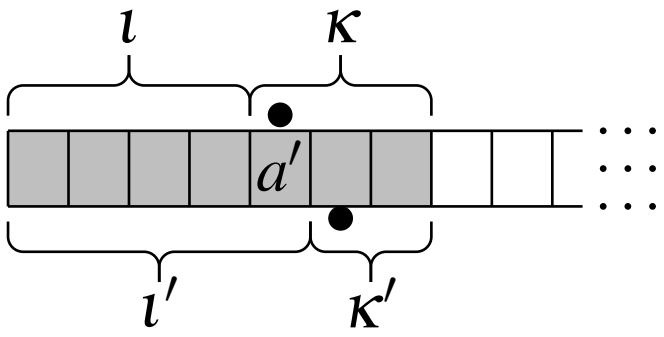
\begin{center}
$\iota \const{a'} = \iota' \wedge ((\kappa = \const{a} \kappa' \wedge \neg
(\kappa' = \quo{})) \vee (\kappa = \const{a} \wedge \kappa' = \quo{\tyhja}))$
\end{center}
\mb\hfill
\begin{pspicture}(44,21)
\psframe*[linecolor=lightgray](0,8)(28,13)
\nauhaYhteinen
\psline[linearc=1](22,18)(22,16)(16,16)(16,14)
\psline[linearc=1](22,18)(22,16)(28,16)(28,14)
\rput[t](22,21){$\kappa$}
\rput[t](22,8){$\bullet$}
\psline[linearc=1](10,3)(10,5)(0,5)(0,7)
\psline[linearc=1](10,3)(10,5)(20,5)(20,7)
\rput[b](10,0){$\iota'$}
\psline[linearc=1](24,3)(24,5)(20,5)(20,7)
\psline[linearc=1](24,3)(24,5)(28,5)(28,7)
\rput[b](24,0){$\kappa'$}
\end{pspicture}\hfill
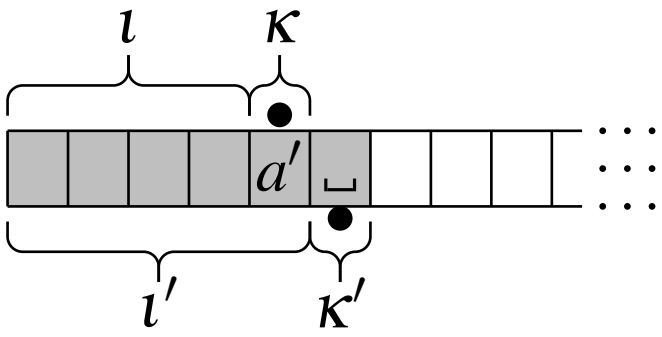
\begin{pspicture}(44,21)
\psframe*[linecolor=lightgray](0,8)(24,13)
\nauhaYhteinen
\psline[linearc=1](18,18)(18,16)(16,16)(16,14)
\psline[linearc=1](18,18)(18,16)(20,16)(20,14)
\rput[t](18,21){$\kappa$}
\rput[b](22,9){\tyhja}
\rput[t](22,8){$\bullet$}
\psline[linearc=1](10,3)(10,5)(0,5)(0,7)
\psline[linearc=1](10,3)(10,5)(20,5)(20,7)
\rput[b](10,0){$\iota'$}
\psline[linearc=1](22,3)(22,5)(20,5)(20,7)
\psline[linearc=1](22,3)(22,5)(24,5)(24,7)
\rput[b](22,0){$\kappa'$}
\end{pspicture}\hfill\mb

\Vali
For each internal state, we need a name that is a string.
As names, we use the strings $1$, $10$, $11$, $100$, $101$, $110$, \ldots\ as
far as needed.
We denote by $\const{q}$ the shortest string constant that represents the name
of $q$, and use $\eta$ and $\eta'$ as variables that contain the name of the
state before and after the transition.
We denote by $\Delta_T(\iota, \eta, \kappa, \iota', \eta', \kappa')$ the
following formula.
In it, the disjunction is formed over all transitions of the Turing machine
$T$.
\begin{center}
$\displaystyle \bigvee \eta = \const{q} \wedge \eta' = \const{q'} \wedge
\big(\Delta_{(q, a, q', a', d)}(\iota, \kappa, \iota', \kappa')\big)$
\end{center}
It has no free variables other than $\iota$, $\eta$, $\kappa$, $\iota'$,
$\eta'$, and $\kappa'$.
In a computation of $T$, the configuration $(\iota, \eta, \kappa)$ is followed
by $(\iota', \eta', \kappa')$ if and only if $\Delta_T(\iota, \eta, \kappa,
\iota', \eta', \kappa')$ holds.

\newcommand{\B}{\langle}
\newcommand{\Q}{|}
\newcommand{\A}{\rangle}
In what follows, because our minimum possible alphabet contains only a few
symbols, the symbols $($, $=$, and $)$ have double roles, namely as symbols in
formulas and as tags that mark the three components $\iota$, $\eta$, and
$\kappa$ of a configuration.
Because that is confusing, when they are used in the latter role, they are
written as $\B$, $\Q$, and $\A$.

\pagebreak[2]
An accepting computation of the Turing machine $T$ on input $\sigma$ with
output $\rho$ can be represented by a string $\lambda$ of the following form,
where each $(\iota_i, \eta_i, \kappa_i)$ is a configuration of $T$.
\begin{center}
$\pi \B \iota_0 \pi \Q \eta_0 \pi \A \kappa_0 \pi \B \iota_1 \pi \Q \eta_1 \pi
\A \kappa_1 \pi \cdots \pi \B \iota_n \pi \Q \eta_n \pi \A \kappa_n \pi$
\end{center}
The substrings $\pi \B$, $\pi \Q$, and $\pi \A$ (that is, $\pi ($, $\pi {=}$,
and $\pi )$) always indicate that some $\iota_i$, $\eta_i$, or $\kappa_i$
follows.

The formula $\acccomp(\sigma, \lambda, \rho)$ shown in
Figure \ref{F:Turing-kaava} expresses the exact conditions for $\lambda$ to be
such a string.
It has no free variables other than $\sigma$, $\lambda$, and~$\rho$.

\begin{figure}
\mb\hfill
\begin{tabular}{@{}rr@{~~}l@{~~}l@{~~}l@{}}
1 & $\exi{\pi}$ & \multicolumn{3}{@{}l@{}}{%
  $(\exi{\delta} \pi = \delta \quo[\qa]{\qb} \wedge \vainHipsu)$}\\
2 & $\wedge$ & \multicolumn{3}{@{}l@{}}{$(\eiSisallaPi{\sigma}{\rho})$}\\
3 & $\wedge$ & \multicolumn{3}{@{}l@{}}{$(\exi{\beta} \lambda = \pi \quo{\B}
  \pi \quo{\Q} \const{\hat q} \pi \quo{\A} \sigma \quo{\tyhja} \pi \beta)$}\\
4 & $\wedge$ & \multicolumn{3}{@{}l@{}}{$(\exi{\alpha} \exi{\kappa} \lambda =
  \alpha \pi \quo{\B} \rho \pi \quo{\Q} \const{\breve q} \pi \quo{\A} \kappa
  \pi \wedge \eiSisalla{\kappa}{\pi})$}\\
5 & $\wedge$ & \multicolumn{3}{@{}l@{}}{$\fal{\alpha} \fal{\iota} \fal{\eta}
  \fal{\kappa} \fal{\beta}$}\\
6 &&&& $\lambda = \alpha \pi \quo{\B} \iota \pi \quo{\Q} \eta \pi \quo{\A}
  \kappa \pi \beta$\\
7 &&& $\wedge$ & $(\eiSisallaPi{\iota}{\kappa}) \ \wedge\ \neg (\beta =
  \quo{})$\\
8 && $\rightarrow$ & \multicolumn{2}{@{}l@{}}{%
  $\exi{\iota'} \exi{\eta'} \exi{\kappa'} \exi{\gamma}$}\\
9 &&&& $\beta = \quo{\B} \iota' \pi \quo{\Q} \eta' \pi \quo{\A} \kappa' \pi
  \gamma \wedge (\eiSisallaPi{\iota'}{\kappa'})$\\
10 &&& $\wedge$ & $\Delta_T(\iota, \eta, \kappa, \iota', \eta', \kappa')$
\end{tabular}\hfill\mb
\caption{$\acccomp(\sigma, \lambda, \rho)$, that is, $\lambda$ expresses an
accepting computation of $T$ on input $\sigma$ with output
$\rho$.}\label{F:Turing-kaava}
\end{figure}

Lines 1 and 2 are almost the same as earlier.
They state that $\pi$ is of the form $\qa \cdots \qa \qb$, and that $\pi$ does
not occur as a substring of $\sigma$ or $\rho$.
Lines 3 and 4 ensure that the first and last configurations are as described
earlier.

Lines 5, 6, and 7 pick out any configuration other than the last one.
Line 7 guarantees that $\iota$ and $\kappa$ cannot contain $\pi$ as a
substring.
Neither can $\eta$, because by line 10, it consists of no symbols other than
$0$ and $1$.
For the same reason, $\const{\hat q}$ and $\const{\breve q}$ do not contain
$\pi$.

Lines 8 and 9 state that the picked configuration is immediately followed by a
configuration.
According to line 10, this configuration can be reached from the preceding one
by a transition of $T$.
\end{proof}

Lemma \ref{L:Tk-kaava} has the following consequence.

\begin{theorem}\label{T:ll-kaava}
For every computably enumerable set $A$, there exists a formula whose only
free variable is $\sigma$ and which is true if and only if $\sigma \in A$.
For every computable function $f$, there exists a formula whose only free
variables are $\sigma$ and $\rho$ and which is true if and only if $f(\sigma)
= \rho$.
\end{theorem}
\begin{proof}
If $A$ is a computably enumerable set, then there exists a Turing machine $T$
that accepts it, and $\sigma \in A$ if and only if $\exi{\lambda} \exi{\rho}
\acccomp(\sigma, \lambda, \rho)$.
If $f$ is a computable function, then there exists a Turing machine $T$ that
computes it, and $f(\sigma) = \rho$ if and only if $\exi{\lambda}
\acccomp(\sigma, \lambda, \rho)$.
\end{proof}

\noindent
Many proof systems consist of an \emph{axiom system} that expresses properties
of the domain of discourse as formulas, and \emph{inference rules} that can be
used to derive formulas from formulas (or even from nothing).
However, this is not a necessary requirement in this paper.
By a \emph{proof system} we mean any system that takes a formula and a
``certificate'' as inputs and replies or does not reply ``correct''.
Not replying ``correct'' means replying something else or nothing at all.

In concatenation theory, the formula and certificate are strings, and in
arithmetic they are natural numbers.
The certificate may represent a (correct or incorrect) proof in the usual
sense, but it may also represent a description of the computation of a Turing
machine, or something else.
This makes it possible to also use decision algorithms as (parts of) proof
systems.
In the rest of this paper, in the context of the formal language, ``proof''
should be understood in this wider sense that covers both traditional proofs
and other types of certificates.
Where necessary for clarity, we use the phrases ``correct proof'' and
``incorrect proof''.

The proof system \emph{proves} the formula if and only if there is at least
one certificate that makes it reply ``correct''.
Not proving a formula does not necessarily mean disproving the formula;
instead, it only means failure to prove it.
A proof system is \emph{sound} if and only if it only proves true formulas,
and \emph{complete} if and only if it proves every true formula.
The negated notions are \emph{unsound} and \emph{incomplete}.

By Gödel's time, it was well understood that a proof system has to be in some
sense ``realistic''.
Otherwise one could claim that every theory has a sound and complete proof
system, namely the one whose axioms are precisely the true formulas, and the
inference rules can only pick an axiom and do nothing else.
While this is correct in some technical sense, it completely misses the
practical point of proof systems by listing all goals among the starting
points.
Therefore, the word ``effective'' had been introduced to mean that the proof
system is ``realistic''.
However, the notion was informal, and it was not yet known how to formalise
it.
Some attempts had been made, but they were not fully satisfactory.

The situation changed radically when Turing introduced his machines
\cite{Tur36}.
It was soon widely accepted that ``effective'' should be formalised as
\emph{computable} or \emph{computably enumerable}, depending on whether the
Turing machine should always reply ``correct'' or ``incorrect'', or whether
there could be no reply instead of ``incorrect''.
The possibility that the Turing machine may fail to halt makes the distinction
between these two of fundamental importance, by denying the possibility of
always reasoning ``incorrect'' from the absence of ``correct''.
We call a proof system computable or computably enumerable depending on
whether the relation ``certificate is correct for formula'' is computable or
computably enumerable.

\newcommand{\isproof}{\ms{is\_proof}}
Let $\isproof(\lambda, \psi)$ be $\exi{\rho} \acccomp(\psi, \lambda, \rho)$.
Gödel's first incompleteness theorem assumes computability, but we can now
prove a variant for which computable enumerability suffices.
We will come back to this issue in Section \ref{S:Göd}.

\begin{theorem}\label{T:kevyt_merkkijono}
Every computably enumerable proof system for the language of character strings
either proves some false closed formula or fails to prove some true closed
formula.
\end{theorem}
\begin{proof}
By definition, for every computably enumerable proof system, there exists a
Turing machine $T$ that accepts the set of pairs consisting of a formula and
its proof.
The following closed formula states ``there is no proof for me''.
If there is a proof for it, then it is not true.
If there is no proof for it, then it is true yet without a proof.
\begin{center}
$\exi{\sigma} \big( \neg \exi{\lambda} \isproof( \lambda,
  \sigma \quo{\qa \cdots \qa} \quo[\qa\qa]{\qa\qb}
  \sigma \quo{\qa \cdots \qa} \quo[\qa\qa]{\qa\qb} ) \big)
\wedge \sigma {~=}$\\
$\quo[\qa \cdots \qa\qa]{\exi{\sigma} \big( \neg \exi{\lambda} \isproof(
  \lambda,
  \sigma \quu{\qa \cdots \qa} \quu[\qa\qa]{\qa\qb}
  \sigma \quu{\qa \cdots \qa} \quu[\qa\qa]{\qa\qb} ) \big)
\wedge \sigma {~=}}$
\end{center}\vspace{-2mm}
\end{proof}

\section{Transferring incompleteness to arithmetic}\label{S:lukuihin}

The size of the alphabet can always be made a prime number by introducing
additional symbols.
In this section, we first employ a well-known bijection from strings to
natural numbers.
Then we show that if the size of the alphabet is a prime number, then for
every atomic formula on strings there is a formula on natural numbers that has
the same truth value, when the input to the latter is obtained from the input
to the former by the bijection.
Using this, we prove the counterpart of Theorem~\ref{T:kevyt_merkkijono} for
natural numbers.
In formulas on the latter, no non-logical symbols other than $0$, $1$, $+$,
and $\cdot$ are used.
Every natural number can be represented as a constant term of the form $0$ or
$(1 + \ldots + 1)$.

Let $p$ be the size of our alphabet.
We number the symbols of the alphabet starting from one.
In what follows, each $c'_i$ is a symbol and $c_i$ is its number.
Following the bijective numeration used by Smullyan~\cite{Smu61}, we assign to
the string $c'_1 c'_2 \cdots c'_n$ the following number.
\newcommand{\num}{\mathit{num}}
\begin{equation}\label{E:num}
\num(c'_1 c'_2 \cdots c'_n) \ =\ c_1p^{n-1} + c_2p^{n-2} + \ldots + c_{n-2}p^2
+ c_{n-1}p + c_n
\end{equation}
Quine~\cite{Qui46} uses the same encoding in the opposite direction for the
case $p = 2$.

In the sequel, we also allow a constant symbol or a variable of our formal
language in place of the argument of $\num$.
In that case, the actual argument is, of course, the string represented by the
constant symbol or contained in the variable.

\begin{lemma}
The function $\num$ is a bijection from strings to natural numbers.
\end{lemma}
\begin{proof}
The number of the empty string is $0$.
The right-hand side of (\ref{E:num}) can be written in the form
$\sum_{i=0}^{n-1} p^i + \sum_{i=0}^{n-1} (c_{n-i} - 1)p^i$.
Its latter sum ranges over the numbers $0$, \ldots, $p^n - 1$, so strings of
the same length are mapped to consecutive natural numbers.
When moving from the last string of length $n$ to the first string of length
$n+1$, the first sum increases by $p^n$ and the latter changes from $p^n-1$ to
$0$, so the value increases by $1$.
\end{proof}

\newcommand{\cat}{\ms{cat}}
Now we can construct a formula $\cat(x, y, z)$ on natural numbers that
corresponds to the concatenation of strings.
The symbol $\const{p}$ is not a variable, but of the form $(1 + \ldots + 1)$,
where there are $p$ ones.
We assume that for each instance of $\cat(t_x, t_y, t_z)$, where $t_x$, $t_y$,
and $t_z$ are terms, the names of the bound variables $k$, $i$, $j$ and $h$
are chosen so that they do not clash with the names occurring in $t_x$, $t_y$,
and~$t_z$.
\begin{equation}\label{E:cat}
\begin{array}{rr@{~~}l}
1 & \exi{k} & (\fal{i} \fal{j} k = i \cdot j \rightarrow i = 1 \vee \exi{h} i
  = \const{p} \cdot h)\\
2 & \wedge & (\exi{h} \const{p} \cdot y+1+1+h = \const{p} \cdot k+y)\\
3 & \wedge & (\exi{h} \const{p} \cdot y+1 = k+y+h)\\
4 & \wedge & z=k \cdot x+y
\end{array}
\end{equation}

\begin{lemma}
Let the size $p$ of the alphabet be a prime number.
Then\\
$\cat(\num(\sigma), \num(\rho), z)$ is true if and only if $z = \num(\sigma
\rho)$.
\end{lemma}
\begin{proof}
From the definition of string concatenation and (\ref{E:num}) we get the
following.
$$\num(c'_1 \cdots c'_n d'_1 \cdots d'_m) \ =\ p^m \num(c'_1 \cdots c'_n) +
\num(d'_1 \cdots d'_m)$$
By choosing $x = \num(c'_1 \cdots c'_n)$ and $y = \num(d'_1 \cdots d'_m)$, we
see that, by line 4, it suffices to prove $k = p^m$.
Since $p$ is a prime number, line 1 states that $k$ is a power of $p$.
By (\ref{E:num}), $\sum_{i=0}^{m-1} p^i \leq y < \sum_{i=0}^m p^i$, so $p^m =
(p-1)\sum_{i=0}^{m-1} p^i + 1 \leq (p-1)y + 1 < (p-1) \sum_{i=0}^m p^i + 1 =
p^{m+1}$.
Thus, $k$ is the desired power of $p$ if and only if $k \leq (p-1)y+1 < pk$.
Line 3 states that $k \leq (p-1)y+1$, and by line 2, $(p-1)y+1 < pk$.
\end{proof}

The preceding formula generalises naturally to more than two strings.
From it, we obtain a formula for the equality of the concatenations of two
sequences of strings.

\begin{lemma}\label{L:equal}
Let the size of the alphabet be a prime number, $n > 0$, $m > 0$, and
$\ms{equal}(x_1, \ldots, x_n, y_1, \ldots, y_m)$ be the formula displayed
below.
We have $\sigma_1 \cdots \sigma_n = \rho_1 \cdots \rho_m$ if and only if
$\ms{equal}\big(\num(\sigma_1), \ldots, \num(\sigma_n), \num(\rho_1),
\ldots, \num(\rho_m)\big)$ holds.
$$\exi{x} \cat_n(x_1, \ldots, x_n, x) \wedge \cat_m(y_1, \ldots, y_m, x)$$
Here $\cat_1(x_1, x)$ is $x_1 = x$ and $\cat_{i+1}(x_1, \ldots, x_{i+1}, x)$
is $\exi{y} \cat_i(x_1, \ldots, x_i, y) \wedge \cat(y, x_{i+1}, x)$, where $x$
and $y$ are distinct variables other than $x_1, \ldots, x_n, y_1, \ldots,
y_m$.
\end{lemma}
\begin{proof}
By induction, we obtain that $\cat_i(\num(\tau_1), \ldots, \num(\tau_i), x)$
holds if and only if $x = \num(\tau_1 \cdots \tau_i)$.
Thus, $\ms{equal}(\ldots)$ holds if and only if $\num(\sigma_1 \cdots
\sigma_n) = \num(\rho_1 \cdots \rho_m)$.
From this the claim follows because $\num$ is a bijection.
\end{proof}

\newcommand{\nat}{\mathsf{nat}}
\noindent
Terms in the language of strings may contain parentheses, but these can be
omitted without changing their meaning.
After that, atomic formulas are of the form $t_1 \cdots t_n = u_1 \cdots u_m$,
where each $t_i$ and $u_j$ is a constant symbol or a variable symbol.

Any formula $\varphi$ on strings can be transformed into a formula
$\nat(\varphi)$ on natural numbers by replacing each atomic formula in
$\varphi$ with the formula $\ms{equal}(x_1, \ldots, x_n,\allowbreak y_1,
\ldots, y_m)$ as follows.
If $t_i$ is a constant symbol, then $x_i$ is the constant term representing
the number $\num(t_i)$.
If $t_i$ is a variable symbol, then $x_i$ is the same variable symbol.
A constant or variable symbol $u_j$ yields $y_j$ in the same way.

\begin{lemma}\label{L:nat_tee}
There is a Turing machine that computes the function $\varphi \mapsto
\nat(\varphi)$.
\end{lemma}
\begin{proof}[Proof sketch.]%
It is widely accepted that every algorithm described precisely in words can be
implemented by a Turing machine.
The formula $\varphi$ can be read from left to right while keeping track of
whether we are inside a constant symbol.
Initially, we are not.
When we are not, $\qa \cdots \qa \qb$ enters a constant symbol, and when
encountered again, it exits the constant symbol.
When $t$ is a constant symbol, we obtain $\num(t)$ by (\ref{E:num}).

Variable symbols are recognised by occurrences of $v$ that are not inside a
constant symbol.
Atomic formulas are recognised by occurrences of $=$ that are not inside a
constant symbol.
Renaming quantified variables to avoid name clashes can be started by finding
the largest $i$ such that $i = 0$ or $v \ldots_i v$ occurs in $\varphi$, where
$\ldots_i$ is $i$ in binary without leading zeros.
\end{proof}

\begin{lemma}\label{L:nat_tosi}
The formulas $\varphi$ and $\nat(\varphi)$ have the same free variables.
Assume that the size of the alphabet is a prime number.
The formula $\varphi$ is true under string values $\sigma_i$ of its free
variables if and only if $\nat(\varphi)$ is true under numerical values
$\num(\sigma_i)$ of its free variables.
\end{lemma}
\begin{proof}
The first claim follows directly from the definition of $\nat$.

Lemma~\ref{L:equal} gives the latter claim for atomic formulas on strings.
Structural induction generalises it to all formulas on strings.
For the connectives $\neg$, $\wedge$, $\vee$, $\rightarrow$, and
$\leftrightarrow$, the claim is obvious.
Since $\num$ is a bijection, as a quantified string variable $\sigma$ ranges
over all strings, $\num(\sigma)$ ranges over all natural numbers.
Therefore, $\fal{\sigma} \varphi$ is true if and only if $\nat(\fal{\sigma}
\varphi)$, that is, $\fal{x} \nat(\varphi)$, is true, where $x$ is the same
variable symbol as $\sigma$ but takes natural numbers rather than strings as
values.
The same holds for $\exists$.
\end{proof}

We are ready to prove the main result of this section.

\begin{theorem}\label{T:kevyt_lukuteoria}
Every computably enumerable proof system for the language of natural numbers
with $0$, $1$, $+$, and $\cdot$ either proves some false closed formula or
fails to prove some true closed formula.
\end{theorem}
\begin{proof}
Choose a language of strings whose alphabet size is a prime number.
By Lemmas~\ref{L:nat_tee} and~\ref{L:nat_tosi}, we obtain a computably
enumerable proof system for it from a Turing machine that first transforms
$\varphi$ into $\nat(\varphi)$ and then proceeds like the Turing machine
representing the proof system for natural numbers.
In this way, a proof system for natural numbers yields a proof system for
strings.
Thus, Theorem~\ref{T:kevyt_merkkijono} implies the corresponding result for
natural numbers.
\end{proof}

\section{Gödel's and Rosser's versions}\label{S:Göd}

Theorems~\ref{T:kevyt_merkkijono} and~\ref{T:kevyt_lukuteoria} explicitly talk
about formulas being true but not provable.
One may ask: if they are not provable, how can we claim that they are true?

The contemporary answer appeals, at least implicitly, to the notion of ``true
arithmetic''.
Mathematicians and logicians nowadays take its existence for granted (whatever
``existence'' means in this context), or at least talk as if they did.
It is the intended interpretation of the language of natural numbers with $0$,
$1$, $+$, and~$\cdot$.
It contains no ``infinite numbers'', that is, extra numbers in addition to $0,
1, 2, \ldots$.
Somewhat more formally, it is the smallest structure that satisfies Peano's
axioms, in the sense that any structure that satisfies them has a substructure
that is isomorphic to true arithmetic.
By Tennenbaum's theorem~\cite{Ten59}, it is the only interpretation where
addition and multiplication are computable.
(There is no ``true set theory'' in a similarly strong
sense~\cite{Koe13,Vää24}.)

Gödel was well aware of the existence of true but unprovable closed formulas
in arithmetic~\cite{Ken22}.
However, in his time, the prevailing intellectual climate---from finitism in
mathematics to positivism elsewhere---held that rigorous arguments should not
rely on unobservable notions such as truth.
So Gödel's contemporaries would have asked the question with which this
section began.
To convince them, he developed a version of the incompleteness theorem that
does not appeal to truth~\cite{Göd31}:
under certain conditions, there is a closed formula such that the proof system
proves neither it nor its negation, or is unacceptable in a sense that will be
discussed later in this section.
Later, Rosser found a way to modify the result so that the proof system proves
neither the formula nor its negation, or proves both of them~\cite{Ros36}.

If multiplication is removed from the non-logical symbols, checking the truth
of closed formulas becomes algorithmically decidable~\cite{Pre29}.
Because Gödel's and Rosser's theorems deny decidability, they must rely on at
least some properties of natural numbers beyond addition.
What Theorem~\ref{T:kevyt_lukuteoria} relied on in arithmetic was assumed via
the notion of ``truth''.
But Gödel's and Rosser's theorems do not rely on ``truth''.
So the necessary properties of arithmetic must be assumed in another way.
Furthermore, for the proofs of these theorems to go through, the proof system
must also be able to derive some additional logical consequences.

To discuss the formulation of the assumptions, it is useful to introduce
\emph{bounded quantifiers}.
In the case of natural numbers, they are $\fal{i < c} \varphi$ and $\exi{i <
c} \varphi$, where $c$ does not depend on $i$.
They mean the same as $\fal{i} i < c \rightarrow \varphi$ and $\exi{i} i < c
\wedge \varphi$.
The notation $i < c$ can be mimicked in our formal language by $\exi{x} c =
i+x+1$, where $x$ is a variable that does not occur elsewhere.
Therefore, $\fal{i < c} \varphi$ and $\exi{i < c} \varphi$ can be interpreted
as abbreviations.

In the case of strings, it is better to compare their lengths instead of the
strings themselves.
So we use $\fal{\sigma \leq_{||} \gamma} \varphi$ and $\exi{\sigma \leq_{||}
\gamma} \varphi$ to denote that $\varphi$ holds for all, or at least one, of
the strings $\sigma$ that are at most as long as $\gamma$, which does not
depend on $\sigma$.
They, too, can be interpreted as abbreviations.
The claim $\sigma \leq_{||} \gamma$ can be expressed by a complicated formula
that claims that there is a $\tau$ such that $|\sigma \tau| = |\gamma|$ and
compares the lengths as in Section \ref{S:kevyt}, again choosing new bound
variables so that no name clashes arise.

We will present Gödel's theorem for both strings ($\Sigma^*$) and arithmetic
($\mathbb{N}$).
It suffices that the proof systems can do what is described below (and that,
if necessary, they try everything in their capacity when attempting to prove
something).

\begin{assumption}\label{A:skills}
Theorems \ref{T:Gödel_merkkijono} ($\Sigma^*$) and \ref{T:Gödel_luvut}
($\mathbb{N}$) assume that the proof systems can
\begin{enumerate}

\item
$\mathbb{N}$:
Compute the values of all numerical expressions over $0$, $1$, $+$, and
$\cdot$.

$\Sigma^*$:
Compute the concatenation of any two string constants.

\item
Decide whether the results of two such computations are or are not equal.

\item
$\mathbb{N}$:
Given any formula $\varphi(i)$ and constant values for its free variables
other than $i$, for any constant value $c$, construct $0, 1, 2, \ldots, c-1$,
evaluate each of $\varphi(0)$, $\varphi(1)$, $\varphi(2)$, \ldots,
$\varphi({c-1})$, and take the conjunction or disjunction of the results.
(This will be used to evaluate $\fal{i < c} \varphi(i)$ and $\exi{i < c}
\varphi(i)$.)

$\Sigma^*$:
Given any formula $\varphi(\sigma)$ and constant values for its free variables
other than $\sigma$, for any constant string $\gamma$, construct every string
that is at most as long as $\gamma$, evaluate $\varphi(\sigma)$ for each of
them, and take the conjunction or disjunction of the results.
(This will be used to evaluate $\fal{\sigma \leq_{||} \gamma} \varphi(\sigma)$
and $\exi{\sigma \leq_{||} \gamma} \varphi(\sigma)$.)

\item
Perform any logical reasoning that can be performed only using the rules in a
typical first-order natural deduction system (including equality), without
using $\forall$-introduction and $\forall$-elimination.
In practice, this means that the proof systems master all rules regarding the
symbols $=$, $\neg$, $\wedge$, $\vee$, $\rightarrow$, $\leftrightarrow$, and
$\exists$ used in mainstream mathematics.
\hfill$\Box$

\end{enumerate}
\end{assumption}

Parts 1 to 3 are about the domain of discourse (natural numbers or strings).
We will show that they yield a decision algorithm, with which much of what is
needed in the sequel can be done.
Parts 1 to 3 about natural numbers really are a short and natural list of
assumptions.
Many children can do the first two and construct the $0, 1, \ldots, c-1$ of
the third by the age of ten.
However, logicians tend to express essentially the same properties in a manner
called \emph{Robinson arithmetic}~\cite{Rob50}.
It is better suited for rigorous reasoning about proof systems.
\begin{center}
\begin{tabular}{l@{~}r}
\multicolumn{2}{r}{$\fal{a} \neg (a + 1 = 0)$}\\
\\
$\fal{a}$ & $a + 0 = a$\\
$\fal{a}$ & $a \cdot 0 = 0$
\end{tabular}\hspace{7mm}
\begin{tabular}{r@{~}r@{~}c@{~}l}
$\fal{a} \fal{b}$ & \multicolumn{3}{@{}l}{$a+1 = b+1 \rightarrow a = b$}\\
$\fal{b}$ & \multicolumn{3}{@{}l}{$b = 0 \vee \exi{c} b = c+1$}\\
$\fal{a} \fal{b}$ & $a + (b+1)$ & $=$ & $(a+b) + 1$\\
$\fal{a} \fal{b}$ & $a \cdot (b+1)$ & $=$ & $a \cdot b + a$\\
\end{tabular}
\end{center}

In the case of a proof system consisting of axioms and inference rules, parts
1 to 3 can be integrated into it by introducing eight inference rules: if
they yield ``yes'', conclude the formula $\fal{i < c} \varphi(i)$, $\exi{i <
c} \varphi(i)$, $\fal{\sigma \leq_{||} \gamma} \varphi(\sigma)$, or
${\exi{\sigma \leq_{||} \gamma}} \varphi(\sigma)$ in question, and otherwise
conclude its negation.

The decision algorithm is as follows.
If all quantifiers of an arithmetic formula are bounded and all free variables
of the formula are given constant values, then the formula can be evaluated by
brute force.
Evaluate $+$, $\cdot$, $=$, $\neg$, $\wedge$, $\vee$, $\rightarrow$, and
$\leftrightarrow$ according to their definitions.
Given the value of $c$, evaluate $\fal{x < c} \varphi(x)$ and $\exi{x < c}
\varphi(x)$ by evaluating $\varphi(0)$, $\varphi(1)$, \ldots,
$\varphi(c-1)$ and taking the conjunction or disjunction of the results.
The ability to do these steps was a major part of Assumption \ref{A:skills}.
The same works for formulas on strings, although the notion of ``bounded'' is
somewhat different.
It is well known how to list all strings that are at most as long as a given
string.
Concatenation of strings is trivial to evaluate.
Again, Assumption \ref{A:skills} assumed these skills.

It is dull but not difficult to check that all bound string variables in the
formula $\acccomp(\sigma, \lambda, \rho)$ in Lemma \ref{L:Tk-kaava} are in a
context where longer strings than $\lambda$ do not matter.
Namely, existential quantifications can yield true only if the quantified
string is a substring of $\lambda$, and each universal quantification contains
an implication whose antecedent is false if the quantified string is longer
than $\lambda$.
The same applies to $\isproof(\lambda, \psi)$, because it was defined as
$\exi{\rho} \acccomp(\psi, \lambda, \rho)$, and also $\rho$ is a substring of
$\lambda$ by line 4 of Figure \ref{F:Turing-kaava}.
As a consequence, the meaning of $\isproof(\lambda, \psi)$ does not change if
all quantifiers in it are replaced by quantifiers that are bounded by
$\lambda$.
Together with Assumption \ref{A:skills}, this means that for every $\psi$ and
$\lambda$, the proof system correctly proves either $\isproof(\lambda, \psi)$
or its negation.
We have the following lemma.

\newcommand{\phii}{\ms{phi}}
\newcommand{\lbd}{\ms{lam}}
\begin{lemma}\label{L:is-proof}
Let $\varphi$ be a formula and $\phii$ a constant term that denotes $\varphi$.
The proof system proves $\varphi$ if and only if there is a string $\lbd$ such
that the proof system proves $\isproof(\lbd, \phii)$.
If the proof system does not prove $\varphi$, then for every string $\lambda$,
the proof system proves $\neg \isproof(\lambda, \phii)$.
\end{lemma}

In Section~\ref{S:kevyt} we defined completeness in terms of ``truth''.
According to the usual notion of ``truth'', each closed formula is either true
or false.
In this section we avoid appealing to ``truth''.
To do so, we re-define incompleteness in a way that makes sense without that
notion:
A proof system is \emph{incomplete} if and only if there is a closed formula
such that the proof system proves neither it nor its negation.
Completeness in the first sense implies completeness in the second sense, but
not the other way round, because the latter proof system can prove the wrong
one of a formula and its negation.

The notion of ``sound'' also has to be replaced.
Here humankind has been wise enough to introduce a different word.
A proof system is \emph{inconsistent} if and only if it proves both a formula
and its negation.
(Here ``closed'' is not needed.)
A sound proof system cannot be inconsistent.

Inconsistency clearly makes a proof system unacceptable in mainstream
mathematics.
However, Gödel did not use it in his theorem, probably because before
extending his already complicated argument to cover it, he hit another notion
that was easier to deal with and almost equally unacceptable.
That notion is called \emph{$\omega$-inconsistency}.
It means that for some $\varphi(x)$, the system proves both $\exi{x}
\varphi(x)$ and each one of the following: $\neg \varphi(0)$, $\neg
\varphi(1)$, $\neg \varphi(2)$, \ldots.
That is, the system proves that there is some number with property $\varphi$,
but of each concrete number it proves that that number cannot be the ``some
number''.
(It is sometimes assumed that $x$ is the only free variable of $\varphi$, but
the concept is meaningful with just any set of free variables.)

Inconsistency implies $\omega$-inconsistency, because it follows from
inconsistency that every formula can be proved.

Gödel's theorem says that under certain assumptions, every proof system is
incomplete or $\omega$-inconsistent.
One may speculate that the theorem should not need any assumptions on
arithmetic, because lacking them would make the proof system incomplete.
However, this is not the case, because in the absence of some correct
knowledge, consistency does not prevent the proof system from having incorrect
knowledge.
For instance, the non-logical part of the axiom system could consist of the
single axiom $\fal{x} x = 0$.
Then $0$ would be the only number, $1$ would be a synonym for it, and every
addition and multiplication would result in it.
Every atomic formula would be provable.
Propositional logic together with the removal of all quantifiers would
constitute a consistent and complete proof system.

We are now ready to prove Gödel's first incompleteness theorem for strings.
Standard versions of the theorem assume that the proof system is computable.
However, in our construction, the task where computability is needed can be
performed by the brute-force decision algorithm.
By Assumption \ref{A:skills}, the proof system has the capability of the
algorithm.
As a consequence, computable enumerability suffices for the rest of the proof
system.

\begin{theorem}\label{T:Gödel_merkkijono}
Every computably enumerable proof system on concatenation theory that has the
capabilities listed in Assumption \ref{A:skills} is either incomplete or
$\omega$-inconsistent.
\end{theorem}
\newcommand{\tqs}{\textnormal{"}}
\newcommand{\sgm}{\ms{sig}}
\newcommand{\Sgm}{\sgm\tqs\sgm\tqs}
\newcommand{\muu}{\ms{mu}}
\begin{proof}
Because the formula in the proof of Theorem \ref{T:kevyt_merkkijono} is long
and hard to read, we call it $G$ and abbreviate it as $\exi{\sigma} \big(\neg
\exi{\lambda} \isproof(\lambda, \sigma\tqs\sigma\tqs)\big) \wedge \sigma =
\sgm$, where the $\tqs$ and $\sgm$ stand for the corresponding parts in the
original formula.
So $G$ is the formula and $\Sgm$ is a constant term that denotes $G$.
From $G$ the proof system proves $\neg \exi{\lambda} \isproof(\lambda, \Sgm)$.
From $\neg G$ it proves $\exi{\lambda} \isproof(\lambda, \Sgm)$.

If some string $\lbd$ proves $G$, then the proof system proves both $G$ and,
by Lemma \ref{L:is-proof}, $\isproof(\lbd, \Sgm)$.
The latter implies $\exi{\lambda} \isproof(\lambda, \Sgm)$.
So the proof system is inconsistent.

The case remains where there is no such string.
By Lemma \ref{L:is-proof} the proof system proves $\neg \isproof(\quo{},
\Sgm)$, $\neg \isproof(\quo{0}, \Sgm)$, $\neg
\isproof(\quo{\neg(0{=}1)},\allowbreak
\Sgm)$, and so on for every string constant.
If the proof system proves $\neg G$, then it also proves $\exi{\lambda}
\isproof(\lambda, \Sgm)$.
Thus it is $\omega$-inconsistent.
In the opposite case it is incomplete, because it proves neither $G$ nor $\neg
G$.
\end{proof}

To transfer Theorem \ref{T:Gödel_merkkijono} to arithmetic, we again use the
construction in Section~\ref{S:lukuihin}.

\begin{theorem}\label{T:Gödel_luvut}
Every computably enumerable proof system for the language of natural numbers
with $0$, $1$, $+$, and $\cdot$ that has the capabilities listed in Assumption
\ref{A:skills} is either incomplete or $\omega$-inconsistent.
\end{theorem}
\begin{proof}
Because the proof system for arithmetic is computably enumerable, it can be
represented as a Turing machine $T_\mathbb{N}$.
Choose an alphabet whose size is a prime number.
Consider the Turing machine $T_{\Sigma^*}$ that first translates any formula
on strings to a formula in arithmetic and then runs $T_\mathbb{N}$.
To apply Theorem \ref{T:Gödel_merkkijono} to $T_{\Sigma^*}$, we argue that if
$T_\mathbb{N}$ satisfies the assumptions of Theorem \ref{T:Gödel_luvut}, then
$T_{\Sigma^*}$ satisfies the assumptions of Theorem \ref{T:Gödel_merkkijono}.

The translation preserves the structure of the formulas, as it only replaces
the atomic formulas on strings by formulas in arithmetic.
Different representations of the same string map to the same number, so
$T_\mathbb{N}$ proves them equal and thus $T_{\Sigma^*}$ proves them equal.
Thus the assumption that $T_\mathbb{N}$ can do all first-order reasoning
concerning $=$, $\neg$, \ldots, $\exists$ immediately means that also
$T_{\Sigma^*}$ can do them.
Furthermore, if $T_{\Sigma^*}$ proves both $\varphi$ and $\neg \varphi$, then
$T_\mathbb{N}$ proves both $\nat(\varphi)$ and $\nat(\neg \varphi)$; if
$T_{\Sigma^*}$ proves neither $\varphi$ nor $\neg \varphi$, then
$T_\mathbb{N}$ proves neither $\nat(\varphi)$ nor $\nat(\neg \varphi)$; and if
$T_{\Sigma^*}$ proves both $\exi{\sigma} \varphi(\sigma)$ and $\neg
\varphi(\quo{})$, $\neg \varphi(\quo{\qa})$, $\neg \varphi(\quo[\qa]{\qb})$,
\ldots, where all strings are covered, then $T_\mathbb{N}$ proves both
$\exi{x} \nat(\varphi)(x)$ and $\neg \nat(\varphi)(0)$, $\neg
\nat(\varphi)(1)$, $\neg \nat(\varphi)(2)$, \ldots, where all natural numbers
are covered.

We need to argue that the arithmetic capabilities listed in Assumption
\ref{A:skills} imply corresponding skills on strings.
Points 1 and 2 are clear by Lemma \ref{L:nat_tosi}.

For point 3, we have to check that formulas on strings where all quantifiers
are bounded translate to formulas in arithmetic where all quantifiers are
bounded.
The function $\num$ is a bijection that maps strings of length $k$ to numbers
in the range $\frac{p^k - 1}{p-1}$ to $\frac{p^{k+1} - 1}{p-1} - 1$.
Therefore, for the quantifiers in the original formula, the bound $\alpha
\leq_{||} \lambda$ translates to the bound $\num(\alpha) < \frac{p^{|\lambda|
+ 1} - 1}{p-1}$.
Strict bounds for the quantifiers in $\cat(x, y, z)$ (\ref{E:cat}) and Lemma
\ref{L:equal} are more difficult to find, but $p^{\ell+1}$ suffices, where
$\ell$ is the sum of the lengths of the $\sigma_1, \ldots, \sigma_n, \rho_1,
\ldots, \rho_m$ in Lemma \ref{L:equal}.
These bounds can be computed in the translation.
As a consequence, the assumed arithmetic capabilities imply the capabilities
on strings assumed by Theorem \ref{T:Gödel_merkkijono}.
\end{proof}

Rosser replaced the formula $G$ in the proof of Theorem
\ref{T:Gödel_merkkijono} with a formula $R$ that says: if $R$ has a proof,
then $\neg R$ has a ``smaller'' proof.
Because he was using natural numbers, ``smaller'' meant that the natural
number that encodes the proof of $\neg R$ is smaller than the natural number
that encodes the proof of $R$.
The corresponding $R$ for strings says ``if $R$ has a proof, then $\neg R$ has
a shorter proof.''
We have already seen how to express ``$\alpha \leq_{||} \beta$'' in the
language, and ``shorter'' can be expressed as ``$\neg (\beta \leq_{||}
\alpha)$''.
Our version of $R$ can be abbreviated as follows.
$$\exi{\sigma} \big(\exi{\mu} \isproof(\mu, \sigma\tqs\sigma\tqs) \rightarrow
\exi{\lambda <_{||} \mu} \isproof(\lambda, \quo{\neg}
\sigma\tqs\sigma\tqs)\big) \wedge \sigma = \sgm$$
From it the proof system proves the following, and vice versa.
\begin{equation}\label{E:Rosser}
\exi{\mu} \isproof(\mu, \Sgm) \rightarrow \exi{\lambda <_{||} \mu}
\isproof(\lambda, \quo{\neg} \Sgm)
\end{equation}

\begin{theorem}\label{T:Rosser_merkkijono}
Every computably enumerable proof system on concatenation theory that has the
capabilities listed in Assumption \ref{A:skills} has a closed formula
$\varphi$ such that the proof system proves either both or neither of
$\varphi$ and $\neg \varphi$.
\end{theorem}
\begin{proof}
Assume first that $R$ has a proof $\muu$.
By Lemma \ref{L:is-proof}, the proof system proves $\isproof(\muu, \Sgm)$,
from which $\exi{\mu} \isproof(\mu, \Sgm) \wedge \mu = \muu$ follows.
It and (\ref{E:Rosser}) imply $\exi{\lambda <_{||} \muu} \isproof(\lambda,
\quo{\neg} \Sgm)$.
If $\neg R$ also has a proof, then $R$ qualifies as $\varphi$.
Otherwise $\neg R$ does not have a shorter proof than $\muu$.
Therefore, the proof system proves $\neg \exi{\lambda <_{||} \muu}
\isproof(\lambda, \quo{\neg} \Sgm)$ by the capability of the decision
algorithm.
So $\exi{\lambda <_{||} \muu} \isproof(\lambda, \quo{\neg} \Sgm)$ qualifies as
$\varphi$.

From now on, $R$ does not have a proof.
If also $\neg R$ lacks a proof, then the proof system proves neither $R$ nor
$\neg R$.
Otherwise let $\lbd$ be a proof of $\neg R$.
By Lemma \ref{L:is-proof}, the proof system proves $\isproof(\lbd, \quo{\neg}
\Sgm)$.
From $\neg R$ via the negation of (\ref{E:Rosser}) the proof system obtains
$\exi{\mu} \isproof(\mu, \Sgm) \wedge \neg \exi{\lambda} {\lambda <_{||} \mu}
\wedge \isproof(\lambda, \quo{\neg} \Sgm)$, that is, $R$ has a proof and $\neg
R$ does not have a shorter proof.
Together these yield $\exi{\mu} \isproof(\mu, \Sgm) \wedge \isproof(\lbd,
\quo{\neg} \Sgm)\allowbreak \wedge {\neg (\lbd <_{||} \mu)}$.
It implies $\exi{\mu \leq_{||} \lbd} \isproof(\mu, \Sgm)$, that is, $R$ has a
proof that is at most as long as $\lbd$.
However, the capability of the decision algorithm proves its negation, because
$R$ has no proofs.
So it qualifies as $\varphi$.
\end{proof}

The next theorem follows from Theorem \ref{T:Rosser_merkkijono} by similar
reasons as Theorem \ref{T:Gödel_luvut} follows from Theorem
\ref{T:Gödel_merkkijono}.

\begin{theorem}\label{T:Rosser_luvut}
Every computably enumerable proof system for the language of natural numbers
with $0$, $1$, $+$, and $\cdot$ that has the capabilities listed in Assumption
\ref{A:skills} has a closed formula $\varphi$ such that the proof system
proves either both or neither of $\varphi$ and $\neg \varphi$.
\end{theorem}

\section{Conclusions}\label{S:concl}

The first trick in this paper was the introduction of an infinite set of
different delimiters to mark the beginning and end of a string constant, so
that a delimiter could be chosen that does not appear in the string.
The delimiters are designed so that they cannot overlap.
Furthermore, concatenation is represented as in mainstream mathematics: by
putting the strings next to each other with nothing in between.
These make it possible to implement self-reference as in (\ref{E:self-ref}).
There the longest delimiters in the self-referring formula are mentioned
inside the formula by the concatenation of two string constants with shorter
delimiters.
While (\ref{E:self-ref}) may take some effort to grasp, it is significantly
simpler than typical diagonal lemmas.

To appreciate the content of the first incompleteness theorem, it is necessary
to understand the condition ``computable'' or ``computably enumerable'' in it.
We use Turing machines, because they are easy to simulate by formulas.
Furthermore, the modern definitions of ``computable'' and ``computably
enumerable'' use them instead of, say, recursive functions as defined via
explicit use of recursion and projection.
The simulation of Turing machines by formulas in Section~\ref{S:kevyt} is
somewhat long and contains many dull details.
However, conceptually it is simple.

While informal reasoning is central to mainstream mathematics education,
formal proof systems are not.
We chose to use the language of mainstream mathematics.
In particular, observations such as $2+3 = 1+4 \neq 1+2$ are made via decision
algorithms, not via logical proofs.
We took the ability to make such observations as needed as a central part of
the description of the assumptions made by the theorems.
This does not mean that the proof system must contain such a decision
algorithm, it only means that the proof system must be able to derive the same
conclusions.

The assumption on the logical reasoning capabilities of the proof system is
essentially full first-order reasoning, excluding the rules for (unbounded)
$\forall$.
Such reasoning is central to mathematics education.
We can omit $\forall$, because it does not occur unbounded (not even disguised
as $\neg \exists$) in the formulas that the proof system needs to reason
about.
That is, the relevant formulas belong to the set called $\Sigma_1$.
This is a well-known fact (e.g.,~\cite{Raa22}).

What has perhaps not been pointed out before is that the proof system can be
split into two parts, where the main part need not be computable; computable
enumerability suffices.
The proof system has to be able to prove that a given string or number is not
a correct certificate or correct proof of a given formula.
However, that task is computable and can be performed by a decision algorithm.
This makes it possible, for instance, to use axiom schemas that are computably
enumerable but not computable.

The mapping from formulas on strings to formulas on natural numbers is simple.
It preserves the structure of the formulas above the original atomic formulas.
Original quantifier bounds map to bounds in the translated formulas, and
sufficiently large bounds for the new quantifiers introduced by the
translation of the atomic formulas are easy to find.

Altogether, to understand the proofs in this paper, some mathematical maturity
is needed, but much less than with the standard proofs.
In particular, the notoriously difficult Gödel numbering and diagonal lemma
became much simpler; and our description of the assumed arithmetic
capabilities is accessible to a wider audience than Robinson arithmetic.

\paragraph{Declaration on the use of AI}
A free version of Gemini was used extensively to search for additional earlier
literature and check the text both mathematically and linguistically.
All main ideas are by the human author.
Sections \ref{S:merkkijonot}, \ref{S:kevyt}, and \ref{S:lukuihin} are largely
based on a draft originally written in 2022 in Finnish without any assistance
from AI.
Gemini was used to provide a raw translation of the draft into English.

\bibliographystyle{plain}
\bibliography{string_incompleteness}

@article{CFM74,
  author  = {John Corcoran and William Frank and Michael Maloney},
  title   = {String Theory},
  journal = {The Journal of Symbolic Logic},
  volume  = {39},
  number  = {4},
  pages   = {625--637},
  year    = {1974}
}

@article{Göd31,
  author  = {Kurt G{\"o}del},
  title   = {{\"U}ber formal unentscheidbare {S}{\"a}tze der {P}rincipia
    {M}athematica und verwandter {S}ysteme {I}},
  journal = {Monatshefte f{\"u}r Mathematik und Physik},
  volume  = {38},
  number  = {1},
  pages   = {173--198},
  year    = {1931}
}

@article{Grz05,
  author    = {Andrzej Grzegorczyk},
  title     = {Undecidability without Arithmetization},
  journal   = {Studia Logica},
  volume    = {79},
  number    = {2},
  pages     = {163--230},
  year      = {2005},
  url       = {https://doi.org/10.1007/s11225-005-2976-1},
  doi       = {10.1007/s11225-005-2976-1},
  bibsource = {dblp computer science bibliography, https://dblp.org}
}

@incollection{GrZd08,
  author    = {Grzegorczyk, Andrzej and Zdanowski, Konrad},
  title     = {Undecidability and Concatenation},
  booktitle = {Andrzej Mostowski and Foundational Studies},
  editor    = {Ehrenfeucht, Andrzej and Marek, Victor W. and Srebrny, Marian},
  publisher = {IOS Press},
  year      = {2008},
  pages     = {72--91},
  doi       = {10.3233/978-1-58603-782-6-72}
}

@book{Hof79,
  author    = {Hofstadter, Douglas R.},
  title     = {G{\"o}del, Escher, Bach: An Eternal Golden Braid},
  year      = {1979},
  publisher = {Basic Books},
  address   = {New York},
  isbn      = {978-0-465-02685-2}
}

@book{Ken22,
  author    = {Juliette Kennedy},
  publisher = {Cambridge University Press},
  title     = {G\"{o}del's Incompleteness Theorems},
  year      = {2022},
  isbn      = {9781108986991}
}

@incollection{Koe13,
	author       =	{Koellner, Peter},
	title        =	{{Large Cardinals and Determinacy}},
	booktitle    =	{The {Stanford} Encyclopedia of Philosophy},
	editor       =	{Edward N. Zalta},
	howpublished =	{\url{https://plato.stanford.edu/archives/spr2014/entries/large-cardinals-determinacy/}},
	year         =	{2014},
	edition      =	{{S}pring 2014},
	publisher    =	{Metaphysics Research Lab, Stanford University}
}

@article{KrM21,
  author    = {Lars Kristiansen and
               Juvenal Murwanashyaka},
  title     = {First-order concatenation theory with bounded quantifiers},
  journal   = {Archive for Mathematical Logic},
  volume    = {60},
  number    = {1--2},
  pages     = {77--104},
  year      = {2021},
  url       = {https://doi.org/10.1007/s00153-020-00735-6},
  doi       = {10.1007/s00153-020-00735-6},
  bibsource = {dblp computer science bibliography, https://dblp.org}
}

@inproceedings{Pre29,
  author    = {Presburger, Moj{\.z}esz},
  title     = {{\"U}ber die {V}ollst{\"a}ndigkeit eines gewissen {S}ystems der
    {A}rithmetik ganzer {Z}ahlen, in welchem die {A}ddition als einzige
    {O}peration hervortritt},
  booktitle = {Comptes Rendus du I Congr{\`e}s de Math{\'e}maticiens des Pays
    Slaves},
  address   = {Warszawa},
  pages     = {92--101},
  year      = {1929}
}

@article{Qui46,
  author  = {Quine, W. V.},
  title   = {Concatenation as a basis for arithmetic},
  journal = {The Journal of Symbolic Logic},
  volume  = {11},
  number  = {4},
  pages   = {105--114},
  year    = {1946},
  month   = {December},
  url     = {https://www.cambridge.org/core/journals/journal-of-symbolic-logic/article/concatenation-as-a-basis-for-arithmetic/4A4E16B4F4B54751FEDD97C30231963D}
}

@article{Qui62,
  author = {W. V. Quine},
  title = {Paradox},
  journal = {Scientific American},
  volume = {206},
  number = {4},
  pages = {84--99},
  year = {1962},
}

@InCollection{Raa22,
	author       =	{Raatikainen, Panu},
	title        =	{{Gödel’s Incompleteness Theorems}},
	booktitle    =	{The {Stanford} Encyclopedia of Philosophy},
	editor       =	{Edward N. Zalta and Uri Nodelman},
	howpublished =	{\url{https://plato.stanford.edu/archives/spr2026/entries/goedel-incompleteness/}},
	year         =	{2026},
	edition      =	{{S}pring 2026},
	publisher    =	{Metaphysics Research Lab, Stanford University}
}

@inproceedings{Rob50,
  author    = {Robinson, Raphael M.},
  title     = {An Essentially Undecidable Axiom System},
  booktitle = {Proceedings of the International Congress of Mathematicians
    (Cambridge, MA, 1950)},
  volume    = {1},
  pages     = {729--730},
  publisher = {American Mathematical Society},
  year      = {1952}
}

@article{Ros36,
  author  = {J. Barkley Rosser},
  title   = {Extensions of some theorems of {G}{\"o}del and {C}hurch},
  journal = {Journal of Symbolic Logic},
  volume  = {1},
  number  = {3},
  pages   = {87--91},
  year    = {1936}
}

@book{Smu61,
  author    = {Smullyan, Raymond M.},
  title     = {Theory of Formal Systems},
  series    = {Annals of Mathematics Studies},
  number    = {47},
  publisher = {Princeton University Press},
  year      = {1961}
}

@article{Tar35,
   author = {Tarski, Alfred},
   title = {{Der Wahrheitsbegriff in den formalisierten Sprachen}},
   publisher = {Leopoli},
   journal = {Studia Philosophica. Commentarii Societatis Philosophicae
     Polonorum},
   volume = {1},
   pages = {261--405},
   year = {1935},
   url = {https://www.sbc.org.pl/dlibra/publication/24411/edition/21615},
}

@article{Ten59,
  author  = {Stanley Tennenbaum},
  title   = {Non-archimedean models for arithmetic},
  journal = {Notices of the American Mathematical Society},
  volume  = {6},
  number  = {38},
  pages   = {270},
  year    = {1959}
}

@article{Tur36,
  author  = {Turing, Alan M.},
  title   = {On Computable Numbers, with an Application to the
    {Entscheidungsproblem}},
  journal = {Proceedings of the London Mathematical Society, Series 2},
  volume  = {42},
  year    = {1936},
  pages   = {230--265},
  note    = {Published in 1937; read November 12, 1936}
}

@inproceedings{Val14,
  author    = {Antti Valmari},
  editor    = {Zolt{\'{a}}n {\'{E}}sik and Zolt{\'{a}}n F{\"{u}}l{\"{o}}p},
  title     = {A Simple Character String Proof of the ``True but Unprovable''
    Version of {G}{\"{o}}del's First Incompleteness Theorem},
  booktitle = {Proceedings 14th International Conference on Automata and
    Formal Languages, {AFL} 2014, Szeged, Hungary, May 27--29, 2014},
  series    = {Electronic Proceedings in Theoretical Computer Science},
  volume    = {151},
  pages     = {355--369},
  year      = {2014},
  url       = {https://doi.org},
  doi       = {10.4204/EPTCS.151.25}
}

@incollection{Vää24,
	author       =	{Väänänen, Jouko},
	title        =	{{Second-order and Higher-order Logic}},
	booktitle    =	{The {Stanford} Encyclopedia of Philosophy},
	editor       =	{Edward N. Zalta and Uri Nodelman},
	howpublished =	{\url{https://plato.stanford.edu/archives/win2024/entries/logic-higher-order/}},
	year         =	{2024},
	edition      =	{{W}inter 2024},
	publisher    =	{Metaphysics Research Lab, Stanford University}
}

\end{document}